\pdfoutput=1
\documentclass[10pt,a4paper]{article}

\usepackage{amsmath,amsfonts,amssymb}
\usepackage{array}

\newtheorem{proposition}{Proposition}
\newtheorem{remark}{Remark}
\newtheorem{exam}{Example}

\newenvironment{proof}{\par\noindent{\bf Proof }}{{\vskip 0.1cm \hfill$\Box$}}

\begin{document}

\noindent
{\Large \bf  Unified counterexamples to endpoint regularity for linear elliptic equations with singular coefficients }
\par\medskip
\bigskip
\noindent
{\bf Haesung Lee}  \\

\noindent
{\bf Abstract.}
This paper presents unified counterexamples for which standard elliptic regularity results break down for linear elliptic equations with highly singular coefficients in dimensions $d \geq 3$. First, we establish well-posedness for the case where the drift vector field has merely $L^2$-integrability but can be expressed as the gradient of a bounded potential function. Subsequently, we investigate the critical endpoint cases of known regularity results where coefficients or data satisfy borderline integrability conditions. By using a single, explicit function, $\rho(x) = \ln(2 + \frac{1}{\|x\|})$, we present counterexamples to the regularity of solutions for divergence form equations and stationary Fokker-Planck equations. 

\section{Introduction}

Understanding the long-time behavior of dynamical systems is closely related to the regularity properties of their stationary states. In stochastic analysis, for instance, the invariant measure of a diffusion process is determined by the stationary Fokker-Planck equation, which is of elliptic type (see \eqref{infinitesim}). While classical elliptic theory provides a solid foundation for smooth coefficients, the behavior of solutions becomes much more delicate when the coefficients exhibit singularities. Standard regularity estimates often break down at critical integrability endpoints, which has direct implications for the stability analysis of dynamical systems with singular drifts. Motivated by these issues, this paper presents explicit and unified counterexamples showing that standard elliptic regularity results break down for linear elliptic equations with highly singular coefficients in a bounded domain $U \subset \mathbb{R}^d$ with smooth boundary, where $d \ge 3$. To make the discussion precise, we consider the following linear elliptic equation in divergence form:
\begin{equation} \label{maineq2}
\left\{
\begin{alignedat}{2}
- \Delta u - {\rm div}(u\mathbf{G}) + \langle \mathbf{H}, \nabla u \rangle + c\,u &=f -{\rm div} \mathbf{F} && \quad \text{in } U, \\
u &= 0 && \quad \text{on } \partial U,
\end{alignedat}
\right.
\end{equation}
where the coefficients are assumed to satisfy $\mathbf{G}, \mathbf{H} \in L^d(U,\mathbb{R}^d)$, $\mathbf{F} \in L^2(U,\mathbb{R}^d)$, $c \in L^{\frac{d}{2}}(U)$ and $f \in L^{\frac{2d}{d+2}}(U)$.
We call $u$ a weak solution to \eqref{maineq2} if $u \in H^{1,2}_0(U)$ satisfies
\begin{align} \label{maineqfir}
&\int_U \langle \nabla u, \nabla \varphi \rangle
+ \langle u\mathbf{G}, \nabla \varphi \rangle
+ \langle \mathbf{H}, \nabla u \rangle\, \varphi
+ c\,u\varphi \, dx \nonumber \\
&\quad=\int_{U} f \varphi\,dx+ \int_U \langle \mathbf{F}, \nabla \varphi \rangle \, dx
\quad \text{for all } \varphi \in C_0^\infty(U).
\end{align}
Similarly, $u$ is called a local weak solution to \eqref{maineq2} if $u \in H^{1,2}_{loc}(U)$ and satisfies \eqref{maineqfir}.\\
The seminal work \cite{S65} by G. Stampacchia was among the first to establish the existence and uniqueness of weak solutions to \eqref{maineq2} via bilinear form methods.  Later, N.S. Trudinger refined these results in \cite{T73} (cf. \cite{Tma}), which can cover degenerate divergence form operators by employing the weak maximum principle to verify existence and uniqueness. A systematic study of $W^{1,p}$-weak solutions to linear elliptic equations with singular coefficients was carried out in \cite{BKRS15,M66}. Recent results on $W^{1,p}$-weak solutions for equations with $L^d$-drifts have been obtained in \cite{KK19}. For a more detailed discussion of the well-posedness and regularity theory for linear elliptic equations with singular coefficients, we refer the reader to \cite{L25jm} (cf. \cite{L25er}) and the references therein. In particular, ref. \cite{L25jm} extends the classical theory to equations with a positive $L^1$-zero-order term, and ref. \cite{L25er} establishes well-posedness results for equations with $L^d$-drifts under a certain divergence-type condition. \\
Beyond existence and uniqueness, the boundedness of weak solutions plays a crucial role in quantitative analysis, as it is a fundamental step toward establishing continuity. Assuming the existence of a weak solution $u$ to \eqref{maineq2} and that $c-{\rm div}\,\mathbf{G}\geq 0$ in $U$ in the sense of distributions, N.S. Trudinger proved in \cite[Theorem 4.1]{T73} that $u$ is globally bounded under the additional condition that $\mathbf{F} \in L^p(U,\mathbb{R}^d)$ and $f \in L^{\frac{pd}{p+d}}(U)$ with $p \in (d,\infty)$. A natural question is whether the same boundedness result holds at the endpoint cases, such as when $\mathbf{F} \in L^d(U,\mathbb{R}^d)$ or $f \in L^{\frac{d}{2}}(U)$. We show in Example \ref{ex3.2} that the answer is negative by constructing a weak solution that is not locally bounded.\\
Drawing upon concepts from symmetric Dirichlet form theory (cf. \cite{FOT11}), by considering the bilinear form
$$
\int_{U} \langle \nabla f, \nabla g \rangle e^{-\Phi}\,dx, \quad f,g \in H^{1,2}_0(U),
$$
where $\Phi \in H^{1,2}(U) \cap L^{\infty}(U)$, we show in Proposition \ref{l2driftwell} the existence and uniqueness of a weak solution $u$ to
\begin{equation} \label{maingradpo}
\left\{
\begin{alignedat}{2}
- \Delta u +\langle \nabla \Phi, \nabla u \rangle  &=f  && \quad \text{in } U, \\
u &= 0 && \quad \text{on } \partial U,
\end{alignedat}
\right.
\end{equation}
under the assumption that $f \in L^{\frac{2d}{d+2}}(U)$ with $d \ge 3$. Furthermore, the existence of a bounded weak solution is guaranteed provided $f \in L^{q}(U)$ with $q \in (\frac{d}{2}, \infty)$ and $d \ge 2$. Consequently, even if the drift vector field merely possesses $L^2$-integrability, well-posedness remains robustly guaranteed as long as it can be expressed as the gradient of a bounded potential function. However, as we will demonstrate in the forthcoming examples, this robust theory breaks down at the critical integrability endpoints.\\
Turning to local regularity, ref. \cite[Section 7]{S65} shows that if $\mathbf{H}\in L^d(U,\mathbb{R}^d)$, $\mathbf{G},\mathbf{F}\in L^p(U,\mathbb{R}^d)$, $f \in L^{\frac{pd}{p+d}}(U)$, and $c\in L^{\frac{pd}{p+d}}(U)$ for some $p\in(d,\infty)$, then local weak solutions are locally bounded (indeed, locally H\"{o}lder continuous). It is therefore natural to ask whether local boundedness still holds when the assumptions are relaxed to $\mathbf{G}\in L^d(U,\mathbb{R}^d)$ or $c\in L^{\frac{d}{2}}(U)$. We demonstrate in Example \ref{ex3.1} that this is also not the case. Examples \ref{ex3.3}--\ref{ex3.6} further present counterexamples at the endpoint cases for various local and global Sobolev regularity results. These examples demonstrate that the classical elliptic regularity results are essentially sharp and, in general, cannot be improved in some reasonable sense.\\
This work is motivated by the study of the diffusion operator associated with the overdamped Langevin dynamics in stochastic analysis,
\begin{equation} \label{generator}
Lf = \Delta f + \left\langle \frac{\nabla \rho}{\rho}, \nabla f \right\rangle, \quad f \in C_0^{\infty}(\mathbb{R}^d)
\end{equation}
and its infinitesimally invariant measure $\mu := \rho\,dx$, which satisfies
\begin{equation} \label{infinitesim}
\int_{\mathbb{R}^d} Lf \, d\mu = 0 \quad \text{ for all } f \in C_0^\infty(\mathbb{R}^d).
\end{equation}
This perspective is inspired by \cite{BKRS15}, where probabilistic objects are studied within the framework of elliptic PDEs. Motivated by this viewpoint, our main technical contribution is the construction of an explicit function $\rho$ such that
\begin{equation} \label{infinvme1}
\rho \in \bigcap_{r \in (1,d)} H^{1,r}(B_{1}),
\qquad
\rho \notin H_{loc}^{1,d}(B_{1}),
\qquad
\rho \notin L_{loc}^\infty(B_{1}),
\end{equation}
and its logarithmic derivative satisfies
\begin{equation} \label{infinvme2}
\frac{\nabla \rho}{\rho} \in L^d(B_{1},\mathbb{R}^d),
\qquad
\frac{\nabla \rho}{\rho} \notin \bigcup_{r\in(d, \infty)} L_{loc}^r(B_{1},\mathbb{R}^d),
\end{equation}
where $B_{1}:= \{ x \in \mathbb{R}^d:  \|x\|<1 \}$. Through integration by parts, this carefully constructed $\rho$ provides various counterexamples to classical regularity results for linear elliptic equations with singular coefficients.
In particular, it shows that the density of an infinitesimally invariant measure associated with diffusion operators having $L^d$-drifts may fail to be locally bounded and may not belong to $H^{1,d}_{loc}(\mathbb{R}^d)$. Consequently, this demonstrates that the regularity results of \cite{BKRS15,BS17} for stationary Fokker-Planck equations are essentially sharp with respect to the integrability assumptions on the drift coefficients, as detailed in Example \ref{ex3.8}.\\
At first glance, it may seem that the failure of regularity at these critical endpoints is already well understood. However, explicit and unified counterexamples seem to be relatively limited in the literature. Many known examples are tailored to particular equations or to a single type of irregular behavior. To the best of our knowledge, there is no single explicit construction in the literature that simultaneously captures the failure of local and global boundedness, endpoint $H^{1,r}$- and $H^{2,r}$-regularity, and the loss of regularity for densities of infinitesimally invariant measures in this range of elliptic problems. The examples developed in this paper are intended to make these sharpness phenomena concrete in a unified way. In this sense, the main contribution of the paper is not only to provide counterexamples, but to organize several endpoint failures through one explicit profile within a single framework.\\
The paper is organized as follows.
Section \ref{2thm} presents the well-posedness results for $L^2$-drift coefficients expressed as the gradient of a bounded function. Section \ref{2} is devoted to the construction of a positive function $\rho$ satisfying \eqref{infinvme1} and \eqref{infinvme2}. We also establish its properties, proving that
\begin{equation} \label{infinvme3}
{\rm div}\left(\frac{1}{\rho}\nabla \rho\right) \in L^{\frac{d}{2}}(B_{1}), \qquad
{\rm div}\left(\frac{1}{\rho}\nabla \rho\right) \notin \bigcup_{r \in (\frac{d}{2}, \infty)} L_{loc}^r(B_{1}).
\end{equation}
In Section \ref{3}, using the function $\rho$ constructed in Section \ref{2}, we establish various counterexamples to elliptic regularity. For the reader's convenience, the counterexamples established in Section \ref{3} are summarized in Table \ref{tabfaes}.

\begin{table}[!ht]
\centering
\scriptsize
\renewcommand{\arraystretch}{1.15}
\setlength{\tabcolsep}{3pt}
\caption{Summary of the endpoint failures generated by the single profile
$\rho(x)=\ln\!\left(2+\frac{1}{\|x\|}\right)$.}
\label{tabfaes}
\begin{tabular}{|>{\raggedright\arraybackslash}p{2.8cm}|>{\raggedright\arraybackslash}p{4.2cm}|>{\raggedright\arraybackslash}p{4.8cm}|>{\raggedright\arraybackslash}p{3.1cm}|}
\hline
\textbf{Regularity Property} &
\textbf{Endpoint Coefficient/Data Regime} &
\textbf{Failure Exhibited by the Example} &
\textbf{Relevant References} \\
\hline
Local boundedness
&
$\mathbf{G}\in L^d(B_1, \mathbb{R}^d)$, or $c\in L^{\frac d2}(B_1)$ (with $\mathbf{H}=-\mathbf{E}\in L^d(B_1, \mathbb{R}^d)$), or $\mathbf{H}\in \bigcap_{r\in(1,d)}L^r(B_1, \mathbb{R}^d)$
&
Example \ref{ex3.1}: the local weak solution $u=\rho$ satisfies
$u\notin L^\infty_{loc}(B_1)$.
&
\cite[Th\'eor\`eme 7.1]{S65}
\\
\hline
Global boundedness
&
$\mathbf{F}\in L^d(B_1, \mathbb{R}^d)$, or $f\in L^{\frac d2}(B_1)$ (with $c\in L^{\frac d2}(B_1)$), or $\mathbf{H}\in \bigcap_{r\in(1,d)}L^r(B_1, \mathbb{R}^d)$
&
Example \ref{ex3.2}: the weak solution $u=\hat{\rho}\in H^{1,2}_0(B_1)$ (and also $u=\ln\rho-\ln\ln 3$) satisfies
$u\notin L^\infty_{loc}(B_1)$.
&
\cite[Theorem 4.1]{T73}
\\
\hline
Local $H^{1,r}$-regularity
&
Endpoint $p=d$ for $\mathbf{G}$, or for $\mathbf{H}$ together with $c\in L^{\frac d2}(B_1)$
&
Example \ref{ex3.3}: $u=\rho\notin H^{1,d}_{loc}(B_1)$.
&
\cite[Theorem 1.7.4]{BKRS15}
\\
\hline
Global $H^{1,r}$-regularity
&
Endpoint $\mathbf{F}\in L^d$; see also the delicate regime $f\in L^{\frac d2}(B_1)$ with $c\in L^{\frac d2}(B_1)$
&
Example \ref{ex3.4}: $u=\hat{\rho}\notin H^{1,d}_{loc}(B_1)$.
&
\cite[Theorem 2.1(ii)]{KK19} and \cite[Corollary A.6]{L25jm}
\\
\hline
Local $H^{2,r}$-regularity
&
$V=\Delta\rho/\rho\in L^{\frac d2}(B_1)$, or $\mathbf{H}\in \bigcap_{r\in(1,d)}L^r(B_1, \mathbb{R}^d)$
&
Examples \ref{ex3.5}--\ref{ex3.6}: $u=\rho\notin H^{2,\frac d2}_{loc}(B_1)$.
&
\cite[Th\'eor\`eme 7.1]{S65} and \cite[Theorem 12.2.2]{J13}, or \cite[Theorem 1.5]{F13}
\\
\hline
Stationary Fokker-Planck regularity
&
Drift $\mathbf{G}=\nabla\rho/\rho\in L^d_{loc}(\mathbb{R}^d, \mathbb{R}^d)$
&
Example \ref{ex3.8}: the density $\rho$ is neither in
$H^{1,d}_{loc}(\mathbb{R}^d)$ nor in
$L^\infty_{loc}(\mathbb{R}^d)$.
&
\cite[Corollary 1.6.9]{BKRS15} and \cite[Theorem 3.1]{BS17}
\\
\hline
\end{tabular}
\end{table}

\section{Well-Posedness Results for $L^2$-Drift Coefficients} \label{2thm}
The notation and conventions in this paper follow \cite[Section 2]{L25jm}. We write $B_1:= \{ x \in \mathbb{R}^d: \|x\|<1\}$. For $r \in [1,\infty]$, $H^{1,r}_{loc}(B_1)$ denotes the set of all functions
$g \in L^{r}_{loc}(B_1)$ whose weak derivatives satisfy $\partial_i g \in L^{r}_{loc}(B_1)$
for every $1 \le i \le d$. Likewise, for $r \in [1,\infty]$, we write $H^{2,r}_{loc}(B_1)$ for the set of all
$g \in L^{r}_{loc}(B_1)$ such that $\partial_i g \in L^{r}_{loc}(B_1)$ and
$\partial_j \partial_i g \in L^{r}_{loc}(B_1)$ for all $1 \le i,j \le d$. Throughout this paper, the dimension $d$ is assumed to satisfy $d \ge 3$. \\
The proposition below is particularly noteworthy because it deals with $L^2$-drifts and is therefore not directly covered by \cite{S65, T73}. \begin{proposition} \label{l2driftwell}
Let $U$ be a bounded open subset of $\mathbb{R}^d$ with $d \geq 3$, and let $\Phi \in H^{1,2}(U) \cap L^{\infty}(U)$. Then, the following statements hold:
\begin{itemize}
\item[(i)]
Uniqueness for solutions to \eqref{maingradpo} holds. More precisely, if $v \in H^{1,2}_0(U)$ satisfies
\begin{equation} \label{uniquenessv} 
\int_U \langle \nabla v, \nabla \varphi \rangle + \langle \nabla \Phi, \nabla v \rangle\, \varphi \,dx = 0
\quad \text{for all } \varphi \in C_0^\infty(U),
\end{equation}
then $v = 0$.
\item[(ii)]
If $f \in L^{q}(U)$ with $q \in \left(\frac{d}{2}, \infty\right)$, then there exists a weak solution $u \in H^{1,2}_0(U) \cap L^{\infty}(U)$ to \eqref{maingradpo}.
\item[(iii)]
If $f \in L^{\frac{2d}{d+2}}(U)$, then there exists a weak solution $u$ to \eqref{maingradpo}.
\end{itemize}
\end{proposition}

\begin{proof}
(i)
Assume that $v \in H^{1,2}_0(U)$ satisfies \eqref{uniquenessv}. Then, by density, \eqref{uniquenessv} also holds for all $\varphi \in H^{1,2}_0(U) \cap L^{\infty}(U)$. Let $\psi \in C_0^{\infty}(U)$. By the product rule, we have $e^{-\Phi}\psi \in H^{1,2}_0(U) \cap L^{\infty}(U)$ and
\[
\nabla (e^{-\Phi} \psi) = -e^{-\Phi} \psi \nabla \Phi + e^{-\Phi} \nabla \psi.
\]
Hence,
\begin{align*}
0
&= \int_U \langle \nabla v, \nabla (e^{-\Phi}\psi) \rangle\,dx
   + \int_U \langle \nabla \Phi, \nabla v \rangle\, e^{-\Phi}\psi \,dx \\
&= \int_U e^{-\Phi} \langle \nabla v, \nabla \psi \rangle \,dx.
\end{align*}
By approximating $v$ by elements of $C_0^{\infty}(U)$ with respect to the norm $\|\cdot\|_{H^{1,2}(U)}$, we obtain
\[
\int_U e^{-\Phi} |\nabla v|^2 \,dx = 0.
\]
Therefore, $\nabla v = 0$ a.e. in $U$, and since $v \in H^{1,2}_0(U)$, it follows that $v = 0$.\\ \\
(ii)
By \cite[Theorem 4.1]{T73}, there exists $u \in H^{1,2}_0(U) \cap L^{\infty}(U)$ such that
\begin{equation} \label{orieneriden}
\int_U \langle e^{-\Phi}\nabla u, \nabla \psi \rangle\,dx
= \int_U e^{-\Phi} f \psi\,dx,
\quad \text{for all } \psi \in H^{1,2}_0(U).
\end{equation}
Now, let $\varphi \in C_0^{\infty}(U)$ be given. Then, by the product rule, we have
\[
\varphi e^{\Phi} \in H^{1,2}_0(U) \quad \text{ and } \quad \nabla (\varphi e^{\Phi})= e^{\Phi} \nabla \varphi + \varphi e^{\Phi} \nabla \Phi.
\]
Replacing $\psi$ in \eqref{orieneriden} by $\varphi e^{\Phi}$, we obtain
\[
\int_U \langle \nabla u, \nabla \varphi \rangle\,dx
+ \int_U \left\langle  \nabla \Phi, \nabla u \right\rangle \varphi \,dx
= \int_U f \varphi\,dx,
\quad \text{for all } \varphi \in C_0^{\infty}(U),
\]
and hence, the assertion follows. \\ \\
(iii)
By the Lax-Milgram theorem \cite[Corollary 5.8]{Br11}, there exists $u \in H^{1,2}_0(U)$ satisfying \eqref{orieneriden}. The rest of the proof is analogous to that of part (ii).
\end{proof}

\begin{remark}
The condition $\Phi \in L^{\infty}(U)$ in Proposition \ref{l2driftwell} is essentially sharp for ensuring well-posedness and regularity. Indeed, even if $\Phi \in H^{1,2}(U)$, when $\Phi \in \bigcap_{r \in (d, \infty)} L^{r}(U)$ but $\Phi \notin L^{\infty}(U)$, the uniqueness of solutions to \eqref{maingradpo} can fail, and the boundedness of the solution $u$ may no longer be guaranteed. 
In Case 3 of Example \ref{ex3.2}, with $U=B_1$ and $\Phi(x)=(d-2)\ln\|x\|-\ln(2\|x\|+1)$, one has $\Phi \in H^{1,2}(B_1)\cap \bigcap_{r\in(d,\infty)}L^r(B_1)\setminus L^\infty(B_1)$, while the nonzero function $u=\hat{\rho} \in H^{1,2}_0(B_1)$ solves \eqref{maingradpo} with $f=0$ and is not locally bounded. Hence, both uniqueness and boundedness fail in that example.
\end{remark}

\section{Construction of $\rho$} \label{2}
In this section, we focus on investigating the regularity of the function $\rho$ defined by
\begin{equation} \label{defnrho}
    \rho (x) =\ln\left(2 + \frac{1}{\|x\|}\right), \quad x \in B_1 \setminus \{0\},
\end{equation}
where $d \geq 3$. The motivation for this choice of $\rho$ comes from a classical counterexample in Sobolev space theory. It is well known (see, for instance, ref. \cite[Section 5.6.1]{Eva10}) that the function
\[
v(x)=\ln\ln\left(2+\frac{1}{\|x\|}\right)
\]
belongs to $H^{1,d}_{loc}(\mathbb{R}^d)$ but not to $L^\infty_{loc}(\mathbb{R}^d)$. A key observation is that this classical singular function is exactly of the form $\ln \rho$. Consequently, the singular drift vector field of the operator $L$ defined in \eqref{generator} can be written as the gradient of this unbounded function, namely
\[
\frac{\nabla \rho}{\rho}=\nabla(\ln \rho).
\]
This structural property ensures that $\mu=\rho\,dx$ is an infinitesimally invariant measure for $(L,C_0^\infty(\mathbb{R}^d))$, and it also explains why the logarithmic profile is the natural borderline choice in our construction.\\
From the explicit formula for $\nabla \rho$, we have
\[
\left\|\frac{\nabla \rho(x)}{\rho(x)}\right\|
=
\frac{1}{\ln\!\left(2+\frac{1}{\|x\|}\right)(2\|x\|+1)\|x\|}.
\]
Near the origin, the quantity
$\left\|\frac{\nabla \rho(x)}{\rho(x)}\right\|$
has the same borderline behavior as
\[
\frac{1}{\|x\|\log\left(\frac{1}{\|x\|}\right)}.
\]
This is precisely the critical decay that belongs to $L^d(B_1,\mathbb{R}^d)$ but fails to belong to $L^r_{loc}(B_1,\mathbb{R}^d)$ for every $r>d$. At the same time, $\rho$ itself remains locally unbounded near the origin. Thus, the logarithmic profile gives exactly the borderline singularity needed to generate the endpoint failures studied in this paper. This is different from the model power-type profile $\tilde{\rho}(x):=\|x\|^{-\alpha}$, $\alpha>0$, for which
\[
\left\|\frac{\nabla \tilde{\rho}(x)}{\tilde{\rho}(x)}\right\|=\frac{\alpha}{\|x\|}.
\]
In particular, $\frac{\nabla \tilde{\rho}}{\tilde{\rho}}  \in \bigcap_{r \in (1, d)}L^r(B_1, \mathbb{R}^d)$ and $\frac{\nabla \tilde{\rho}}{\tilde{\rho}} \notin L_{loc}^d(B_1,\mathbb{R}^d)$. Thus, a pure power-type singularity is already too singular for the critical $L^d$ regime considered here.
\begin{proposition} \label{firstprop}
The function $\rho$ defined in \eqref{defnrho} satisfies both \eqref{infinvme1} and \eqref{infinvme2}.
\end{proposition}
\begin{proof}
First, $\rho \notin L^\infty_{loc}(B_1)$, since
\[
\lim_{\|x\|\to 0+}\rho(x)=\lim_{r\to0+}\ln\!\left(2+\frac1r\right)=\infty.
\]
We show that
\begin{equation} \label{integrabilrho}
\rho \in \bigcap_{r\in(1,\infty)}L^r(B_1).
\end{equation}
Let $s\in(1,\infty)$ and $\delta\in(0,1)$. By polar coordinates,
\[
\int_{B_1\setminus B_\delta} |\rho|^s\,dx
=
|\mathbb S^{d-1}|
\int_\delta^1 \left(\ln\!\left(2+\frac1r\right)\right)^s r^{d-1}\,dr,
\]
where $|\mathbb S^{d-1}|$ denotes the surface measure of the unit sphere. Since the integrand is nonnegative, the monotone convergence theorem gives
\begin{equation} \label{inteonva}
\int_{B_1} |\rho|^s\,dx
=
|\mathbb S^{d-1}|
\lim_{\delta\to0+}
\int_\delta^1 \left(\ln\!\left(2+\frac1r\right)\right)^s r^{d-1}\,dr.
\end{equation}
Note that, by L'Hospital's rule,
\begin{equation} \label{lhospi}
\lim_{r\to0+}\frac{\ln\!\left(2+\frac1r\right)}{-\ln r}
=
\lim_{r\to0+}\frac{1}{2r+1}
=1.
\end{equation}
Moreover,
\[
\lim_{r\to0+}(-\ln r)^s r^{d-1}
=
\lim_{t\to\infty}\frac{(\ln t)^s}{t^{d-1}}
=
\lim_{t\to\infty}\left(\frac{\ln t}{t^{\frac{d-1}{s}}}\right)^s
=0,
\]
so that
\[
\int_0^{\frac12}(-\ln r)^s r^{d-1}\,dr<\infty.
\]
Hence, by \eqref{inteonva} and \eqref{lhospi}, we obtain $\rho\in L^s(B_1)$. Since
$s\in(1,\infty)$ was arbitrary, \eqref{integrabilrho} follows.\\
Next, we prove \eqref{infinvme1}. A direct computation yields
\begin{equation} \label{gradien}
\nabla\rho(x)
=
-\frac{x}{(2\|x\|+1)\|x\|^2},
\qquad x\in B_1\setminus\{0\}.
\end{equation}
Let $s\in(1,d)$ and $\delta\in(0,1)$. Again, by polar coordinates,
\[
\int_{B_1\setminus B_\delta}\|\nabla\rho\|^s\,dx
=
|\mathbb S^{d-1}|
\int_\delta^1 \left(\frac{1}{(2r+1)r}\right)^s r^{d-1}\,dr.
\]
Since
\[
\int_0^1 r^{d-s-1}\,dr<\infty
\qquad\text{for }s<d,
\]
the monotone convergence theorem implies that $\nabla\rho\in L^s(B_1,\mathbb R^d)$.\\
On the other hand, let $\varepsilon\in(0,\frac12)$ and $\delta\in(0,\varepsilon)$. Then,
\[
\int_{B_\varepsilon\setminus B_\delta}\|\nabla\rho\|^d\,dx
=
|\mathbb S^{d-1}|
\int_\delta^\varepsilon \left(\frac{1}{(2r+1)r}\right)^d r^{d-1}\,dr.
\]
Since $2r+1\le 2$ on $(0,\frac12)$, we obtain
\[
\int_{B_\varepsilon\setminus B_\delta}\|\nabla\rho\|^d\,dx
\ge
\frac{|\mathbb S^{d-1}|}{2^d}
\int_\delta^\varepsilon r^{-1}\,dr.
\]
Letting $\delta\to0+$, the right-hand side diverges to $\infty$. Hence,
$\nabla\rho\notin L^d_{loc}(B_1,\mathbb R^d)$, and therefore, \eqref{infinvme1} holds.\\
Now, we prove \eqref{infinvme2}. By \eqref{gradien},
\[
\left\|\frac{1}{\rho}\nabla\rho\right\|
=
\frac{1}{\ln\!\left(2+\frac1{\|x\|}\right)(2\|x\|+1)\|x\|},
\qquad x\in B_1\setminus\{0\}.
\]
Let $\delta\in(0,1)$. Then,
\[
\int_{B_1\setminus B_\delta}
\left\|\frac{1}{\rho}\nabla\rho\right\|^d dx
=
|\mathbb S^{d-1}|
\int_\delta^1
\left(
\frac{1}{\ln\!\left(2+\frac1r\right)(2r+1)r}
\right)^d
r^{d-1}\,dr.
\]
Using \eqref{lhospi}, there exists $c>0$ such that
\[
\ln\!\left(2+\frac1r\right)\ge c(-\ln r)
\qquad\text{for }0<r<\frac12.
\]
Hence,
\[
\int_0^{\frac12}
\left(
\frac{1}{\ln\!\left(2+\frac1r\right)(2r+1)r}
\right)^d
r^{d-1}\,dr
\le
C\int_0^{\frac12}\frac{1}{r(-\ln r)^d}\,dr
=
C\int_{\ln2}^\infty \frac{1}{t^d}\,dt
<\infty.
\]
Therefore,
\[
\frac{1}{\rho}\nabla\rho\in L^d(B_1,\mathbb R^d).
\]
Finally, let $s\in(d,\infty)$, $\varepsilon\in(0,\frac12)$, and $\delta\in(0,\varepsilon)$. Then,
\[
\int_{B_\varepsilon\setminus B_\delta}
\left\|\frac{1}{\rho}\nabla\rho\right\|^s dx
=
|\mathbb S^{d-1}|
\int_\delta^\varepsilon
\left(
\frac{1}{\ln\!\left(2+\frac1r\right)(2r+1)r}
\right)^s
r^{d-1}\,dr.
\]
Since \eqref{lhospi} holds, there exists $C_1>0$ such that
\[
\ln\!\left(2+\frac1r\right)\le C_1(-\ln r)
\qquad\text{for }0<r<\frac12.
\]
Moreover, $2r+1\le 2$ on $(0,\frac12)$. Hence, for some constant $C_2>0$,
\[
\left(
\frac{1}{\ln\!\left(2+\frac1r\right)(2r+1)r}
\right)^s r^{d-1}
\ge
C_2 \frac{1}{r^{\,s-d+1}(-\ln r)^s},
\]
and therefore,
\[
\int_{B_\varepsilon\setminus B_\delta}
\left\|\frac{1}{\rho}\nabla\rho\right\|^s dx
\ge
C_2\int_\delta^\varepsilon \frac{1}{r^{\,s-d+1}(-\ln r)^s}\,dr.
\]
With the substitution $t=-\ln r$, this becomes
\[
\int_\delta^\varepsilon \frac{1}{r^{\,s-d+1}(-\ln r)^s}\,dr
=
\int_{-\ln\varepsilon}^{-\ln\delta}\frac{e^{t(s-d)}}{t^s}\,dt.
\]
Since $s-d>0$, letting $\delta\to0+$ yields
\[
\int_{-\ln\varepsilon}^{-\ln\delta}\frac{e^{t(s-d)}}{t^s}\,dt \to \infty.
\]
Therefore,
\[
\frac{1}{\rho}\nabla\rho\notin L^s_{loc}(B_1,\mathbb R^d)
\qquad\text{for every }s\in(d,\infty),
\]
and hence, \eqref{infinvme2} follows.
\end{proof}

\begin{proposition} \label{prop2}
$\rho$ defined in \eqref{defnrho} satisfies
\begin{equation} \label{infinvme4}
\rho \in \bigcap_{r \in (1,\frac{d}{2})} H^{2,r}(B_{1}),
\qquad
\rho \notin H_{loc}^{2,\frac{d}{2}}(B_{1})
\end{equation}
and
\begin{equation} \label{laplacianrho}
\frac{\Delta \rho}{\rho} \in L^{\frac{d}{2}}(B_{1}), \qquad \frac{\Delta \rho}{\rho} \notin \bigcup_{r \in (\frac{d}{2}, \infty)} L_{loc}^r(B_{1}).
\end{equation}
In particular,
\begin{equation} \label{prodr}
{\rm div}\left(\frac{1}{\rho} \nabla \rho \right)= \frac{\Delta \rho}{\rho} - \frac{\|\nabla \rho\|^2}{\rho^2} \quad \text{ in $B_1$},
\end{equation}
and
\eqref{infinvme3} holds.
\end{proposition}
\begin{proof}
Let $i,j \in \{1,\ldots,d\}$. By \eqref{gradien},
\[
\partial_i \rho(x) \;=\; -\,\frac{x_i}{(2\|x\|+1)\,\|x\|^{2}}, \qquad x\in B_1 \setminus \{0\} .
\]
By the chain rule,
\begin{equation*}
\partial_j\partial_i \rho(x)
= -\,\frac{\delta_{ij}}{(2\|x\|+1)\,\|x\|^{2}}
\;+\;
x_i\left(\frac{2x_j\|x\| + (2\|x\|+1)\,2x_j}{(2\|x\|+1)^2\,\|x\|^{4}}\right),
\quad x\in B_1 \setminus \{0\} ,
\end{equation*}
where $\delta_{ij}$ denotes the Kronecker delta. Then, for any $x \in B_1 \setminus \{0\}$,
\[
\bigl|\partial_j\partial_i \rho (x)\bigr|
\;\le\;
\frac{1}{(2\|x\|+1)\,\|x\|^{2}}+\;
\frac{2}{(2\|x\|+1)^2\,\|x\|}+
\frac{2}{(2\|x\|+1)\,\|x\|^{2}}.
\]
In particular,
\begin{equation} \label{laplacianrho2}
\Delta \rho(x)
\;=\;
\frac{2-d}{(2\|x\|+1)\,\|x\|^{2}}
\;+\;
\frac{2}{(2\|x\|+1)^2\,\|x\|}, \quad x \in B_1 \setminus \{0\}.
\end{equation}
Now, let $s \in (1, \frac{d}{2})$ and $\varepsilon \in (0, \frac12)$.
Then, $\partial_j\partial_i \rho\in L^s(B_1)$, since $\|x\|^{-2}\in L^s(B_1)$. On the other hand,
\[
\partial_1\partial_1 \rho(x) \;=-\,\frac{1}{(2\|x\|+1)\,\|x\|^{2}}
\;+\;
\frac{2x_1^2\|x\| + (2\|x\|+1)\,2x_1^2}{(2\|x\|+1)^2\,\|x\|^{4}},
\quad x\in B_1 \setminus \{0\},
\]
so that $\partial_1\partial_1 \rho\notin L^{\frac{d}{2}}(B_{\varepsilon})$, as this function has a singularity at the origin of the order $\|x\|^{-2}$, which is not in $L^{\frac{d}{2}}(B_{\varepsilon})$. Therefore, \eqref{infinvme4} holds.
Next, we prove \eqref{laplacianrho}. Observe from \eqref{laplacianrho2} that
\[
\frac{\Delta \rho}{\rho}
\;=\;
\underbrace{\frac{2-d}{(2\|x\|+1)\,\|x\|^{2}\,\ln\!\Bigl(2+\frac{1}{\|x\|}\Bigr)}}_{=:f_1}
\;+\;
\underbrace{\frac{2}{(2\|x\|+1)^2\,\|x\|\,\ln\!\Bigl(2+\frac{1}{\|x\|}\Bigr)}}_{=:f_2}.
\]
Using \eqref{lhospi}, we have $f_1\in L^{\frac{d}{2}}(B_1)$, since
\[
\int_{0}^{\frac12}\!\left(\frac{1}{r^{2}(-\ln r)}\right)^{\frac{d}{2}} r^{d-1}\,dr
\;=\;
\int_{\ln 2}^{\infty}\!\frac{1}{t^{\frac{d}{2}}}\,dt
\;<\;\infty .
\]
Let $s\in(\frac{d}{2},d)$  be arbitrary and $\varepsilon \in (0, \frac12)$. Again, by \eqref{lhospi} and $\|x\|^{-1}\in L^{s}(B_1)$, we have $f_2\in L^{s}(B_1)$. In contrast, $f_1\notin L_{loc}^{s}(B_1)$ because
\[
\int_{0}^{\varepsilon}\!\left(\frac{1}{r^{2}(-\ln r)}\right)^{s} r^{d-1}\,dr
\;=\;
\int_{-\ln \varepsilon}^{\infty}\!\frac{e^{t(2s-d)}}{t^{s}}\,dt
\;=\;\infty .
\]
Therefore, $\frac{\Delta\rho}{\rho}=f_1+f_2\in L^{\frac{d}{2}}(B_1)$ and
$\frac{\Delta\rho}{\rho}=f_1+f_2\notin L_{loc}^{s}(B_1)$, which proves \eqref{laplacianrho}. Since $\rho\in C^\infty(B_1\setminus\{0\})$, we have the classical identity
\[
{\rm div}\left(\frac{1}{\rho}\nabla\rho\right)
=
\frac{\Delta\rho}{\rho}
-
\frac{\|\nabla\rho\|^2}{\rho^2}
\qquad\text{in } B_1\setminus\{0\}.
\]
Let $\eta\in C^\infty([0,\infty))$ satisfy
\[
0\le \eta\le 1,\qquad
\eta(t)=0 \ \text{for }0\le t\le 1,\qquad
\eta(t)=1 \ \text{for }t\ge 2,
\]
and $|\eta'(t)|\le C$ for all $t\ge0$. For $\delta\in(0,\frac12)$, define
\[
\eta_\delta(x):=\eta\!\left(\frac{\|x\|}{\delta}\right), \qquad x\in B_1.
\]
Then, for every $\varphi\in C_0^\infty(B_1)$, the function
$\eta_\delta\varphi$ belongs to $C_0^\infty(B_1\setminus\{0\})$. Therefore,
\begin{equation} \label{mainidenti}
-\int_{B_1}\frac{\nabla\rho}{\rho}\cdot \nabla(\eta_\delta\varphi)\,dx
=
\int_{B_1}
\left(
\frac{\Delta\rho}{\rho}-\frac{\|\nabla\rho\|^2}{\rho^2}
\right)\eta_\delta\varphi\,dx.
\end{equation}
Expanding the gradient on the left-hand side gives
\[
-\int_{B_1}\eta_\delta\,\frac{\nabla\rho}{\rho}\cdot \nabla\varphi\,dx
-
\int_{B_1}\varphi\,\frac{\nabla\rho}{\rho}\cdot \nabla\eta_\delta\,dx
=
\int_{B_1}
\left(
\frac{\Delta\rho}{\rho}-\frac{\|\nabla\rho\|^2}{\rho^2}
\right)\eta_\delta\varphi\,dx.
\]
Since $\frac{\nabla \rho}{\rho} \in L^{d}(B_1, \mathbb{R}^d)$ by Proposition \ref{firstprop} and $\frac{\Delta\rho}{\rho} \in L^{\frac{d}{2}}(B_1)$ as shown above, we have
\[
\frac{\Delta\rho}{\rho}-\frac{\|\nabla\rho\|^2}{\rho^2}\in L^1_{loc}(B_1).
\]
Thus, the Lebesgue dominated convergence theorem yields
\[
\lim_{\delta \rightarrow 0+}\int_{B_1}
\left(
\frac{\Delta\rho}{\rho}-\frac{\|\nabla\rho\|^2}{\rho^2}
\right)\eta_\delta\varphi\,dx=
\int_{B_1}
\left(
\frac{\Delta\rho}{\rho}-\frac{\|\nabla\rho\|^2}{\rho^2}
\right)\varphi\,dx.
\]
Likewise, since $\frac{\nabla\rho}{\rho}\in L_{loc}^1(B_1,\mathbb{R}^d)$,
\[
\lim_{\delta \rightarrow 0+}\int_{B_1}\eta_\delta\,\frac{\nabla\rho}{\rho}\cdot \nabla\varphi\,dx=
\int_{B_1}\frac{\nabla\rho}{\rho}\cdot \nabla\varphi\,dx.
\]
Since
${\rm supp}(\nabla\eta_\delta)\subset B_{2\delta}\setminus B_\delta$ and
$|\nabla\eta_\delta(x)|\leq \frac{C}{\delta}$ for some constant $C>0$, we have
\[
\left|
\int_{B_1}\varphi\,\frac{\nabla\rho}{\rho}\cdot \nabla\eta_\delta\,dx
\right|
\le
\frac{C\|\varphi\|_\infty}{\delta}
\int_{B_{2\delta}\setminus B_\delta}
\left\|\frac{\nabla\rho(x)}{\rho(x)}\right\|\,dx.
\]
Using the explicit formula for $\frac{\nabla\rho}{\rho}$, we get for some constant $c>0$
\begin{align*}
\left|
\int_{B_1}\varphi\,\frac{\nabla\rho}{\rho}\cdot \nabla\eta_\delta\,dx
\right|
&\le
\frac{c\|\varphi\|_\infty}{\delta}
\int_{B_{2\delta}\setminus B_\delta}
\frac{1}{\|x\|\,\ln\!\bigl(2+\frac1{\|x\|}\bigr)}\,dx \\
&\le
\frac{c\|\varphi\|_\infty}{\delta}
\int_\delta^{2\delta}
\frac{r^{d-1}}{r\,\ln\!\bigl(2+\frac1r\bigr)}\,dr
=
\frac{c\|\varphi\|_\infty}{\delta}
\int_\delta^{2\delta}
\frac{r^{d-2}}{\ln\!\bigl(2+\frac1r\bigr)}\,dr.
\end{align*}
Since $r\le 2\delta$ on $[\delta,2\delta]$, we have
\[
\ln\!\Bigl(2+\frac1r\Bigr)\ge \ln\!\Bigl(2+\frac1{2\delta}\Bigr),
\]
and therefore,
\[
\left|
\int_{B_1}\varphi\,\frac{\nabla\rho}{\rho}\cdot \nabla\eta_\delta\,dx
\right|
\le
\frac{c\|\varphi\|_\infty}{\delta\,\ln\!\bigl(2+\frac1{2\delta}\bigr)}
\int_\delta^{2\delta} r^{d-2}\,dr
\le
\frac{c\|\varphi\|_\infty\,\delta^{d-2}}
{\ln\!\bigl(2+\frac1{2\delta}\bigr)} \longrightarrow 0 \quad \text{ as $\delta \rightarrow 0+$}
\]
Letting $\delta \rightarrow 0+$ in \eqref{mainidenti}, we conclude that
\[
-\int_{B_1}\frac{\nabla\rho}{\rho}\cdot \nabla\varphi\,dx
=
\int_{B_1}
\left(
\frac{\Delta\rho}{\rho}-\frac{\|\nabla\rho\|^2}{\rho^2}
\right)\varphi\,dx
\qquad\text{for all }\varphi\in C_0^\infty(B_1).
\]
Therefore,
\[
{\rm div}\left(\frac{1}{\rho}\nabla\rho\right)
=
\frac{\Delta\rho}{\rho}
-
\frac{\|\nabla\rho\|^2}{\rho^2}
\quad\text{in } B_1,
\]
which proves \eqref{prodr}. Moreover, since $d\geq 3$, it follows from \eqref{laplacianrho2} that $\Delta\rho<0$ in $B_1\setminus\{0\}$, and therefore
\[
\left|{\rm div}\left(\frac{1}{\rho}\nabla\rho\right)\right|
=
\frac{|\Delta\rho|}{\rho}+\frac{\|\nabla\rho\|^2}{\rho^2}
\geq
\frac{|\Delta\rho|}{\rho}
\quad\text{in } B_1\setminus\{0\}.
\]
Hence,
\eqref{infinvme3} follows from \eqref{laplacianrho} and Proposition \ref{firstprop}.
\end{proof}

\section{Counterexamples to Elliptic Regularity} \label{3}
Throughout this section, let $\rho$ be a function in $B_1$ defined as in \eqref{defnrho}.
By Propositions \ref{firstprop} and \ref{prop2}, $\rho$ satisfies \eqref{infinvme1}--\eqref{infinvme3}. Let
\begin{equation} \label{defnrhohat}
\hat{\rho}:=\rho-\ln 3.
\end{equation}
Then, $\hat{\rho} \in H^{1,2}_0(B_1)$, but $\hat{\rho} \notin L_{loc}^{\infty}(B_1)$.  Let
\begin{equation} \label{defnmathbfe}
\mathbf{E} := -\frac{1}{\rho}\,\nabla \rho.
\end{equation}
By Propositions \ref{firstprop} and \ref{prop2}, $\mathbf{E}$ and its divergence satisfy
\[
\mathbf{E} \in L^d(B_{1},\mathbb{R}^d) \setminus \bigcup_{r \in (d, \infty)} L_{loc}^r(B_{1},\mathbb{R}^d),
\]
and
\[
{\rm div} \mathbf{E} \in L^{\frac{d}{2}}(B_{1}) \setminus \bigcup_{r\in (\frac{d}{2}, \infty)} L_{loc}^r(B_{1}).
\]
Additionally, define
\begin{equation} \label{defnmathbfk}
\mathbf{K}:=-\left( \frac{2-d}{\|x\|} +  \frac{2}{2 \|x\|+1} \right) \frac{x}{\|x\|}, \quad x \in B_1\setminus \{0\}.
\end{equation}
Then, it follows from the direct calculation with \eqref{gradien} and \eqref{laplacianrho2} that
\begin{equation} \label{diffusionequa}
-\Delta \rho + \langle \mathbf{K}, \nabla \rho \rangle =0, \quad \text{ in $B_1$}.
\end{equation}
In particular, it is straightforward that
$$
\mathbf{K} \in \bigcap_{r \in (1, d)} L^r(B_1, \mathbb{R}^d), \qquad \mathbf{K} \notin L_{loc}^d(B_1, \mathbb{R}^d).
$$
Indeed, since $\rho$ is radial, the formulas for $\nabla\rho$ and $\Delta\rho$ obtained above show by direct substitution that
\[
\Delta \rho(x)=\langle \mathbf K(x),\nabla\rho(x)\rangle
\qquad\text{for }x\in B_1\setminus\{0\},
\]
and hence, \eqref{diffusionequa} follows.

\begin{exam}[Counterexamples to local boundedness] \label{ex3.1}
We show that $u:=\rho$ (see \eqref{defnrho}) provides a counterexample for three different endpoint cases of \eqref{maineqfir}.\\ \\
\fbox{\textsf{Case 1:} Counterexample for $\mathbf{G} \in  L^d(B_1, \mathbb{R}^d)$} \\*[0.1cm]
A direct computation yields
\begin{equation}\label{diverform}
\int_{B_1} \big\langle \nabla u + u\,\mathbf{E},\, \nabla \varphi \big\rangle \, dx = 0
\quad \text{for all } \varphi \in C_0^{\infty}(B_1),
\end{equation}
where $\mathbf{E}$ is defined as in \eqref{defnmathbfe}. This shows $u=\rho$ is a local weak solution to  \eqref{maineq2} with coefficients $\mathbf{G} := \mathbf{E} \in L^d(B_1, \mathbb{R}^d)$ and $\mathbf{H}=\mathbf{F}:=0$, $c=f:=0$.\\ \\
\fbox{\textsf{Case 2:} Counterexample for $c \in L^{\frac{d}{2}}(B_1)$} \\*[0.1cm]
Applying integration by parts to \eqref{diverform} gives
\begin{equation}\label{intebydiveform}
\int_{B_1} \left( \big\langle \nabla u, \nabla \varphi \big\rangle
- \big\langle \mathbf{E}, \nabla u \big\rangle \,\varphi
- ({\rm div}\mathbf{E})\, u\, \varphi \right) dx = 0
\quad \text{for all } \varphi \in C_0^{\infty}(B_1).
\end{equation}
This shows $u=\rho$ is a local weak solution to  \eqref{maineq2} with coefficients $\mathbf{H} := -\mathbf{E} \in L^d(B_1, \mathbb{R}^d)$, $c = -{\rm div}\mathbf{E} \in L^{\frac{d}{2}}(B_1)$, and $\mathbf{G}=\mathbf{F}:=0, f:=0$. \\ \\
\fbox{\textsf{Case 3:} Counterexample for $\mathbf{H} \in \bigcap_{r \in (1, d)}L^r(B_1, \mathbb{R}^d)$} \\*[0.1cm]
Applying integration by parts to \eqref{diffusionequa}, we have
\begin{equation} \label{diffuequa}
\int_{B_1} \langle \nabla u, \nabla \varphi \rangle\,dx + \int_{B_1} \langle \mathbf{K}, \nabla u \rangle \varphi \,dx=0 \quad \text{for all } \varphi \in C_0^{\infty}(B_1),
\end{equation}
where $\mathbf{K}$ is defined as in \eqref{defnmathbfk}.
This shows $u=\rho$ is a local weak solution to  \eqref{maineq2} with coefficients $\mathbf{H} := \mathbf{K} \in \bigcap_{r \in (1, d)}L^r(B_1, \mathbb{R}^d)$, $c =f:=0 \in L^{\frac{d}{2}}(B_1)$, and $\mathbf{G}=\mathbf{F}:=0$.\\ \\
However, in all three cases, the solution $u=\rho$ is not locally bounded ($u \notin L^{\infty}_{\text{loc}}(B_1)$). By \cite[Théorème 7.1]{S65},
if $u$ is a local weak solution to  \eqref{maineq2} with
\[
\mathbf{G}  \in L^p(U,\mathbb{R}^d), \quad
\mathbf{H} \in L^d(U,\mathbb{R}^d), \quad
c \in L^{\frac{pd}{p+d}}(U), \quad f=0, \;\mathbf{F}=0
\]
for some $p \in (d,\infty)$, then $u \in L^{\infty}_{\text{loc}}(U)$. The present examples show that this local boundedness result breaks down at the endpoint cases of \eqref{maineqfir} when either $\mathbf{G} \in L^d(U,\mathbb{R}^d)$, $c \in L^{\frac{d}{2}}(U)$ or $\mathbf{H} \in \bigcap_{r \in (1, d)}L^r(U, \mathbb{R}^d)$.
\end{exam}

\begin{exam}[Counterexamples to global boundedness] \label{ex3.2}
Let $u := \hat{\rho}$  (see \eqref{defnrhohat}). We know $u \in H^{1,2}_0(B_1)$, but $u \notin L_{loc}^\infty(B_1)$.
We show that $u=\hat{\rho}$ provides a counterexample for three different endpoint cases of \eqref{maineqfir}. \\ \\
\fbox{\textsf{Case 1:} Counterexample for $\mathbf{F} \in L^d(B_1, \mathbb{R}^d)$} \\*[0.1cm]
Using \eqref{diverform}, we see that $u$ satisfies
\begin{align}
&\int_{B_1} \big\langle \nabla u + u\,\mathbf{E},\, \nabla \varphi \big\rangle \, dx = \int_{B_1} \big\langle -(\ln 3)\,\mathbf{E},\, \nabla \varphi \big\rangle \, dx
\quad \text{for all } \varphi \in C_0^{\infty}(B_1). \label{diverforglob}
\end{align}
This is the weak formulation \eqref{maineqfir} for $u \in H^{1,2}_0(B_1)$ with coefficients:
$\mathbf{G} := \mathbf{E} \in L^d(B_1, \mathbb{R}^d)$, $\mathbf{F} := -(\ln 3)\mathbf{E} \in L^d(B_1, \mathbb{R}^d)$, $\mathbf{H}=0$, and $c=f=0$. \\ \\
\fbox{\textsf{Case 2:} Counterexample for $f \in L^{\frac{d}{2}}(B_1)$} \\*[0.1cm]
Integrating by parts (as in \eqref{diverforglob}) yields
\begin{align}
&\int_{B_1} \big\langle \nabla u, \nabla \varphi \big\rangle
- \big\langle \mathbf{E}, \nabla u \big\rangle \,\varphi
- ({\rm div}\mathbf{E})\, u\, \varphi \, dx \nonumber \\
&= \int_{B_1} (\ln 3)\, ({\rm div}\mathbf{E})\, \varphi \, dx, \quad \text{ for all $\varphi \in C_0^{\infty}(B_1)$. } \label{intebydglob_re}
\end{align}
This is the weak formulation \eqref{maineqfir} with coefficients:
$\mathbf{H} := -\mathbf{E} \in L^d(B_1, \mathbb{R}^d)$, $c := -{\rm div}\mathbf{E} \in L^{\frac{d}{2}}(B_1)$, $f := (\ln 3)\,{\rm div}\mathbf{E} \in L^{\frac{d}{2}}(B_1)$, and $\mathbf{G}=\mathbf{F}:=0$. \\ \\
\fbox{\textsf{Case 3:}  Counterexample for $\mathbf{H} \in \bigcap_{r \in (1, d)}L^r(B_1, \mathbb{R}^d)$} \\*[0.1cm]
Since $\nabla \hat{\rho}=\nabla \rho$, the function
$u=\hat{\rho}$ also satisfies \eqref{diffuequa}. Hence, this is the weak formulation
\eqref{maineqfir} with coefficients: $\mathbf{H} := \mathbf{K} \in \bigcap_{r \in (1, d)}L^r(B_1, \mathbb{R}^d)$, $c =f:=0 \in L^{\frac{d}{2}}(B_1)$, and $\mathbf{G}=\mathbf{F}:=0$.\\ \\
However, by \cite[Theorem 4.1]{T73} (cf. \cite[Theorem 8.16]{GT01}), if $u$ is a weak solution to  \eqref{maineq2} with
\[
\mathbf{G}, \mathbf{H} \in L^d(U,\mathbb{R}^d), \quad
\mathbf{F} \in L^p(U,\mathbb{R}^d), \quad
c \in L^{\frac{d}{2}}(U), \quad
f \in L^{\frac{pd}{p+d}}(U)
\]
for some $p \in (d,\infty)$, and if $c-{\rm div}\,\mathbf{G}\geq 0$ in $U$ in the sense of distributions, then $u \in L^\infty(U)$. In Case 3, this sign condition is satisfied, since $\mathbf{G}=0$ and $c=0$. In Cases 1 and 2, however, we have $c-{\rm div}\,\mathbf{G}=-{\rm div}\mathbf{E}<0$ in $B_1\setminus\{0\}$, so that the sign condition is violated. For the endpoint cases of $\mathbf{F}$ and $f$, we therefore consider in addition the function
\[
w:=\ln\rho-\ln\ln 3.
\]
By Proposition \ref{firstprop}, we have $\nabla w=\frac{\nabla\rho}{\rho}=-\mathbf{E}\in L^d(B_1,\mathbb{R}^d)$, and hence $w\in H^{1,2}_0(B_1)$, but $w\notin L^\infty_{loc}(B_1)$. Moreover,
\[
\int_{B_1}\langle\nabla w,\nabla\varphi\rangle\,dx
=\int_{B_1}\langle-\mathbf{E},\nabla\varphi\rangle\,dx
=\int_{B_1}({\rm div}\mathbf{E})\,\varphi\,dx
\quad\text{for all }\varphi\in C_0^\infty(B_1).
\]
Thus, $w$ is a weak solution to \eqref{maineq2} with $\mathbf{G}=\mathbf{H}=0$, $c=0$ and either $\mathbf{F}=-\mathbf{E}\in L^d(B_1,\mathbb{R}^d)$, $f=0$ or $\mathbf{F}=0$, $f={\rm div}\mathbf{E}\in L^{\frac d2}(B_1)$. Consequently, Case 3 and the function $w$ show that this global boundedness result cannot extend to the endpoint cases when either $\mathbf{F} \in L^d(U,\mathbb{R}^d)$, $f \in L^{\frac{d}{2}}(U)$ or $\mathbf{H} \in \bigcap_{r \in (1, d)}L^r(B_1, \mathbb{R}^d)$.\\
It is worth noting that the drift vector field $\mathbf{K}$ can be explicitly expressed as the gradient of a scalar potential, namely $\mathbf{H} = \mathbf{K} = \nabla \Phi$, where
$$
\Phi(x) = (d-2)\ln\|x\| - \ln(2\|x\|+1).
$$
Observe that $\Phi \notin L_{loc}^\infty(B_1)$, $\Phi \in \bigcap_{r \in (d, \infty)}L^r(B_1)$, $\Phi \in \bigcap_{r \in (1, d)} H^{1,r}(B_1)$, and $\Phi \notin H_{loc}^{1,d}(B_1)$. This observation contrasts with Proposition \ref{l2driftwell}, illustrating that the boundedness condition on the potential function ($\Phi \in L^\infty(U)$) is essential. Indeed, it demonstrates that once the potential becomes unbounded, the boundedness of the solution to \eqref{maingradpo} breaks down, even if the drift is an exact gradient field.
\end{exam}

\begin{exam}[Counterexample to local $H^{1,r}$-regularity] \label{ex3.3}
Let $u := \rho$ (see \eqref{defnrho}). We know from Proposition \ref{firstprop} that $u \in \bigcap_{r \in (1, d)} H^{1,r}(B_1) \setminus H^{1,d}_{\text{loc}}(B_1)$.
Recall from Example \ref{ex3.1} that $u$ satisfies \eqref{diverform} and \eqref{intebydiveform}, both with regular data $f=0$ and $\mathbf{F}=0$. \\ \\
\fbox{\textsf{Case 1:} Counterexample for $\mathbf{G} \in  L^d(B_1, \mathbb{R}^d)$} \\*[0.1cm]
The first equation, \eqref{diverform}, has the coefficients $\mathbf{G} := \mathbf{E} \in L^d(B_1, \mathbb{R}^d)$, $\mathbf{H}=\mathbf{F}:=0$ and $c=f:=0$. \\ \\
\fbox{\textsf{Case 2:} Counterexample for $\mathbf{H} \in  L^d(B_1, \mathbb{R}^d)$ and $c \in L^{\frac{d}{2}}(B_1)$} \\*[0.1cm]
The second equation, \eqref{intebydiveform}, has coefficients $\mathbf{H} := -\mathbf{E} \in L^d(B_1, \mathbb{R}^d)$, $\mathbf{G}=\mathbf{F}:=0$, $f=0$ and $c := -{\rm div}\mathbf{E} \in L^{\frac{d}{2}}(B_1)$. \\ \\
A classical local regularity result  (cf. \cite[Theorem 1.7.4]{BKRS15}) states that if the coefficients $\mathbf{G}, \mathbf{H} \in L^p(U, \mathbb{R}^d)$ for some $p \in (d, \infty)$, and the data $f \in L^{\frac{pd}{p+d}}(U), \mathbf{F} \in L^p(U, \mathbb{R}^d)$, then the solution $u$ inherits this regularity, i.e., $u \in H^{1,p}_{\text{loc}}(U)$.
Our examples show that the local $H^{1,p}$-regularity fails at the endpoint $p=d$.
In Case 1, this occurs when $\mathbf{G}\in L^d(B_1,\mathbb{R}^d)$.
In Case 2, it occurs for an equation with $\mathbf{H}\in L^d(B_1,\mathbb{R}^d)$ together with the additional lower-order coefficient
$c\in L^{\frac d2}(B_1)$.
In both cases, the solution $u=\rho$ does not belong to $H^{1,d}_{loc}(B_1)$.

\end{exam}

\begin{exam}[Counterexamples to global $H^{1,r}$-regularity] \label{ex3.4}
Let $u := \hat{\rho}$ (see \eqref{defnrhohat}). We know $u \in H^{1,2}_0(B_1)$, but by Proposition \ref{firstprop}, $u \notin H_{loc}^{1,d}(B_1)$.
We show that $u=\hat{\rho}$ provides counterexamples to two distinct regularity results. \\ \\
\fbox{\textsf{Case 1:} Counterexample for $\mathbf{F} \in L^d(B_1, \mathbb{R}^d)$} \\*[0.1cm]
From \eqref{diverforglob}, $u$ is a weak solution to  \eqref{maineq2} with
\begin{align*}
&\mathbf{G} := \mathbf{E} \in L^d(B_1, \mathbb{R}^d), \quad \mathbf{F} := -(\ln 3)\mathbf{E} \in L^d(B_1, \mathbb{R}^d),\\
&\;\; \mathbf{H}:=0, \quad c=f:=0.
\end{align*}
Ref. \cite[Theorem 2.1(ii)]{KK19} states that if $u$ is a weak solution to \eqref{maineq2} where $\mathbf{F}\in L^s(U,\mathbb{R}^d)$ for some $s\in(1, d)$, $c=f:=0$, $\mathbf{G} \in L^d(U, \mathbb{R}^d)$, $\mathbf{H}:=0$, then $u\in H^{1,s}_0(B_1)$.
Our example shows \cite[Theorem 2.1(ii)]{KK19} cannot extend to the endpoint $s=d$, since we have $\mathbf{F} \in L^d(B_1, \mathbb{R}^d)$, but the solution $u = \hat{\rho}$ is not in $H_{loc}^{1,d}(B_1)$.\\ \\
\fbox{\textsf{Case 2:} Counterexample for $f \in L^{\frac{d}{2}}(B_1)$} \\*[0.1cm]
From \eqref{intebydglob_re}, $u$ is also a weak solution to  \eqref{maineq2} with
\begin{align*}
&\mathbf{H} = -\mathbf{E} \in L^d(B_1, \mathbb{R}^d), \quad c = -{\rm div}\mathbf{E} \in L^{\frac{d}{2}}(B_1), \\
&\quad f = (\ln 3)({\rm div}\mathbf{E}) \in L^{\frac{d}{2}}(B_1), \quad \mathbf{G}=\mathbf{F}=0.
\end{align*}
By using \cite[Theorem 2.1(ii)]{KK19} and \cite[Corollary A.6]{L25jm}, if $u$ is a weak solution to \eqref{maineq2}, where $f \in L^{\frac{dp}{d+p}}(U)$ for some $p \in(d,\infty)$, $\mathbf{F}=\mathbf{G}=0$, $\mathbf{H} \in L^d(U, \mathbb{R}^d)$ and $c=0$, then $u \in H^{1,p}_0(U)$. Our example shows that the corresponding conclusion fails at $p=d$ if the condition $c=0$ is relaxed to $c\in L^{\frac{d}{2}}(U)$, since we have $c=-{\rm div}\mathbf{E}\in L^{\frac{d}{2}}(B_1)$ and $f \in L^{\frac{d}{2}}(B_1)$, but the solution $u = \hat{\rho}$ is not in $H_{loc}^{1,d}(B_1)$.\\ \\
This example shows that the endpoint regime $f\in L^{\frac d2}(B_1)$ remains delicate in the presence of the lower-order term
$c=-{\rm div}\mathbf E\in L^{\frac d2}(B_1)$.
\end{exam}

\begin{exam}[Counterexample to local $H^{2,r}$-regularity] \label{ex3.5}
Let $u := \rho$ and $V := \dfrac{\Delta \rho}{\rho}$.
By Proposition \ref{prop2}, we know two key facts:
\begin{enumerate}
    \item $V \in L^{\frac{d}{2}}(B_1)$, but $V \notin \bigcup_{r \in (\frac{d}{2}, \infty)} L_{loc}^r(B_1)$ (this is \eqref{laplacianrho}).
    \item $u \in \bigcap_{r \in (1,\frac{d}{2})} H^{2,r}(B_{1})$, but $ u \notin H_{loc}^{2,\frac{d}{2}}(B_1)$  (this is \eqref{infinvme4}).
\end{enumerate}
By the definition of $V$, $u$ is a local weak solution to
\[
-\Delta u + V u = 0 \quad \text{in } B_1,
\]
which has the weak formulation
$$
\int_{B_1} \langle \nabla u, \nabla \varphi \rangle\,dx + \int_{B_1} V u \varphi \,dx = 0, \quad \text{ for all $\varphi \in C_0^{\infty}(B_1)$}.
$$
Indeed, by the definition of $V$ and a direct calculation, one has
\[
-\Delta u+Vu=-\Delta\rho+\frac{\Delta\rho}{\rho}\rho=0
\quad\text{in } B_1.
\]
Now, consider the classical regularity result for $v \in H_{loc}^{1,2}(B_1)$ satisfying
\[
\int_{B_1} \langle \nabla v, \nabla \varphi \rangle\,dx + \int_{B_1} c v \varphi\,dx = 0, \quad \text{ for all $\varphi \in C_0^{\infty}(B_1)$}.
\]
If the coefficient $c \in L_{\text{loc}}^{s}(B_1)$ for some $s \in \big(\tfrac{d}{2}, \infty\big)$, then \cite[Théorème 7.1]{S65} and \cite[Theorem 12.2.2]{J13} imply $v \in H_{loc}^{2,s}(B_1)$. Our construction shows this regularity result is essentially sharp. Indeed, the coefficient $c=V$ is only in the endpoint space $L^{\frac{d}{2}}(B_1)$, and the corresponding solution $u=\rho$ precisely fails to be in $H_{\text{loc}}^{2,\frac{d}{2}}(B_1)$. 
\end{exam}

\begin{exam}[Additional counterexample to local $H^{2,r}$-regularity] \label{ex3.6}
Let $u:=\rho$ and let $\mathbf{K}$ be defined as in \eqref{defnmathbfk}. Then, applying integration by parts to \eqref{diffusionequa}, we obtain \eqref{diffuequa}. This shows $u=\rho$ is a local weak solution to  \eqref{maineq2} with coefficients $\mathbf{H} := \mathbf{K} \in \bigcap_{r \in (1, d)}L^r(B_1, \mathbb{R}^d)$, and $\mathbf{G}=\mathbf{F}:=0$, $c =f:=0$.
Observe that by Proposition \ref{prop2},
$$
u=\rho \in \bigcap_{r \in (1,\frac{d}{2})} H^{2,r}(B_{1}) \setminus H_{loc}^{2,\frac{d}{2}}(B_{1}).
$$
On the other hand, by \cite[Theorem 1.5]{F13}, if $u$ is a local weak solution to  \eqref{maineq2} where $\mathbf{H} \in L^d(B_1, \mathbb{R}^d)$ and $\mathbf{G}=\mathbf{F}=0$, $c=f=0$, then $u \in \bigcap_{r \in (1, d)}H_{loc}^{2,r}(B_1)$. Our construction thus shows that the local regularity result of \cite[Theorem 1.5]{F13} is sharp and that the integrability condition on the drift, $\mathbf{H} \in L^d(B_1, \mathbb{R}^d)$, cannot be relaxed to $\mathbf{H} \in \bigcap_{r \in (1, d)}L^r(B_1, \mathbb{R}^d)$.
\end{exam}

\begin{remark}
Let $u := \rho$. Then, $u$ is a local weak solution to  \eqref{maineq2} with coefficients
$\mathbf{H} = -\mathbf{E} \in L^d(B_1,\mathbb{R}^d)$,
$c = -{\rm div}\mathbf{E} \in L^{\frac{d}{2}}(B_1)$,
and $\mathbf{G} = \mathbf{F} = f = 0$.
On the other hand, if $v$ is a local weak solution to \eqref{maineq2} with
$\mathbf{G} = \mathbf{F} = 0$, $\mathbf{H} = \mathbf{E}$ and $c = f = 0$,
then it follows from \cite[Theorem 1.5]{F13} that
$v \in \bigcap_{r \in (1,d)} H^{2,r}_{loc}(B_1)$.
Thus, our construction shows that the regularity result of \cite{F13}
cannot be extended to the case where an $L^{\frac{d}{2}}$-integrable
zero-order coefficient is present.
\end{remark}

\begin{exam} \label{ex3.8}
{\bf\upshape (Counterexamples to local regularity for stationary Fokker-Planck equations)}
Extend $\rho$ to $\mathbb{R}^d$ by setting $\rho \equiv \ln 3$ on $\mathbb{R}^d \setminus B_1$.
Then, by Proposition \ref{firstprop},
\begin{equation*} \rho \in \bigcap_{r \in (1,d)} H^{1,r}_{loc}(\mathbb{R}^d), \qquad
\rho \notin H^{1,d}_{loc}(\mathbb{R}^d), \qquad
\rho \notin L^\infty_{loc}(\mathbb{R}^d),
\end{equation*}
and
\begin{equation*} \frac{\nabla \rho}{\rho} \in L^d_{loc}(\mathbb{R}^d, \mathbb{R}^d), \qquad
\frac{\nabla \rho}{\rho} \notin \bigcup_{r \in (d,\infty)} L^r_{loc}(\mathbb{R}^d, \mathbb{R}^d).
\end{equation*}
Let $\mathbf{G} := \frac{\nabla \rho}{\rho}$ and $\nu := \rho\,dx$. By \eqref{generator} and integration by parts, our construction satisfies the infinitesimal invariance identity \eqref{infinitesim}, i.e.,
\begin{equation} \label{stafokker}
\int_{\mathbb{R}^d} \big(\Delta f + \langle \mathbf{G}, \nabla f \rangle\big)\, d\nu = 0
\quad \text{for all } f \in C_0^\infty(\mathbb{R}^d).
\end{equation}
Meanwhile, it follows from \cite[Corollary 1.6.9]{BKRS15} that if $\mathbf{G} \in L^p_{loc}(\mathbb{R}^d;\mathbb{R}^d)$ for some $p \in (d,\infty)$ and a locally finite measure $\nu$ satisfies \eqref{stafokker}, then there exists a density $\psi$ of $\nu$ with respect to the Lebesgue measure, i.e., $\nu=\psi\,dx$, such that $\psi \in H^{1,p}_{loc}(\mathbb{R}^d)$. Moreover, applying \cite[Theorem 3.1]{BS17}, we also obtain that the measure $\nu$ has a continuous density. \\ \\
Our construction shows that these regularity statements are essentially sharp in terms of the integrability assumptions on the drift coefficients. We have provided a concrete example of a drift $\mathbf{G} \in L^d_{loc}(\mathbb{R}^d, \mathbb{R}^d)$ and an invariant measure $\nu=\rho\,dx$ that satisfy \eqref{stafokker}, yet whose density $\rho$ is not in $H^{1,d}_{loc}(\mathbb{R}^d)$ (and not even in $L^\infty_{loc}(\mathbb{R}^d)$).
\end{exam}

\section*{Acknowledgments}
This research was supported by the regional innovation system \& education (RISE)-(Regional Growth Innovation LAB) program through the Gyeongbuk RISE Center, funded by the Ministry of Education (MOE) and the Gyeongsangbuk-do, Republic of Korea (2025-rise-15-105).

\centerline{}
\centerline{}
\noindent
Haesung Lee\\
Department of Mathematics and Big Data Science,  \\
Kumoh National Institute of Technology, \\
Gumi, Gyeongsangbuk-do 39177, Republic of Korea, \\
E-mail: fthslt@kumoh.ac.kr, \; fthslt14@gmail.com
\end{document}